\documentclass[11pt,reqno]{amsart}
\usepackage[T1]{fontenc}
\usepackage{lmodern,amsmath,amssymb,mathtools,microtype,tikz,float}
\usepackage[letterpaper,textwidth=6.35in,textheight=8.9in,centering]{geometry}
\usetikzlibrary{arrows.meta}
\usepackage[hidelinks]{hyperref}
\hypersetup{pdftitle={Logarithmic asymptotics for higher-dimensional partitions},
 pdfauthor={Jayashree Kalita and Larry Rolen}}
\newtheorem{theorem}{Theorem}[section]
\newtheorem{proposition}[theorem]{Proposition}
\newtheorem{lemma}[theorem]{Lemma}
\newtheorem*{rmk}{Remark}
\newtheoremstyle{myremark}
  {}{}              
  {\normalfont}     
  {}                
  {\bfseries}       
  {.}               
  {.5em}             
  {}                
\usepackage{graphicx}
\usepackage{comment}
\theoremstyle{myremark}

\newtheorem{corollary}[theorem]{Corollary}
\numberwithin{equation}{section}
\newcommand{\N}{\mathbb N}

\newcommand{\R}{\mathbb R}

\title[Logarithmic asymptotics for higher-dimensional partitions]
{Logarithmic asymptotics for\\higher-dimensional partitions}
\author{Jayashree Kalita}
\address{Department of Mathematics,
	Vanderbilt University, Nashville, TN 37240}
\email{jayashree.kalita@vanderbilt.edu}
\author{Larry Rolen}
\address{Department of Mathematics,
	Vanderbilt University, Nashville, TN 37240}
\email{larry.rolen@vanderbilt.edu}
\date{}
\begin{document}
\begin{abstract}
Let $p_d(n)$ denote the number of $d$-dimensional partitions of $n$.
We prove that for every fixed integer $d\ge3$, there exists a
constant $\alpha_d>0$ such that
\[
\lim_{n\to\infty}\frac{\log p_d(n)}{n^{d/(d+1)}}=\alpha_d.
\]
This resolves the longstanding conjecture on the existence of a leading asymptotic constant for solid partitions and establishes the corresponding result in all higher dimensions.
We also characterize $\alpha_d$ through limiting boxed free energies and a variational formula involving the entropy and volume of height profiles.
\end{abstract}
\maketitle

\section{Introduction}\label{sec:intro}
\subsection{Statement of the main result}
A \emph{$d$-dimensional partition} is a finitely supported array $\pi\colon\N^d\to\N_0$ that is weakly decreasing in each coordinate.
Here $\N$ and $\N_0$ denote the positive and non-negative integers, respectively.
We write $\pi_{\boldsymbol i}\coloneqq \pi(i_1,\ldots,i_d)$ for the entry at position $\boldsymbol i=(i_1,\ldots,i_d)$, $\boldsymbol i$ the base point, and $\pi_{\boldsymbol i}$ the height of $\pi$ above it. 
The size of $\pi$ is given by
\[
|\pi|\coloneqq\sum_{\boldsymbol i\in\mathbb N^d}\pi_{\boldsymbol i},
\]
and $p_d(n)$ counts the number of $d$-dimensional partitions of size $n$, with the convention $p_d(0)\coloneqq1$.
The cases $d=1,2,$ and $3$ correspond to ordinary, plane, and solid partitions, respectively.

Equivalently, a $d$-dimensional partition $\pi$ can be identified with the finite order ideal
\[
I\coloneqq\{(\boldsymbol i,k)\in\mathbb N^{d+1}:1\le k\le\pi_{\boldsymbol i}\}\subseteq \mathbb N^{d+1},
\]
 with the coordinatewise partial order. 
Recall here that an ideal $I$ is a subset of a poset $P$ such that for every $x\in I$ and $y\in P$, $y\le x$ implies $y\in I$. 
Under this correspondence, $|I|=|\pi|$.

MacMahon suggested the products~\cite{MacI} (see also~\cite[Eq.~(7.122)]{Stanley})
\[
\mathcal M_d(q)\coloneqq\prod_{m=1}^\infty(1-q^m)^{-\binom{m+d-2}{d-1}}
\]
as generating functions for $d$-dimensional partitions.
For $d=1$, this reduces to Euler's product, while MacMahon proved the plane partition case in his sixth memoir~\cite{MacVI}.
Using these products, Hardy--Ramanujan~\cite{HR} and Wright~\cite{Wright} give the asymptotic formulas
\[
\log p_1(n)\sim\pi\sqrt{\frac{2n}{3}},\qquad
\log p_2(n)\sim3\biggl({\zeta(3)\over4}\biggr)^{1/3}n^{2/3},
\]
respectively.
More recently, Ono, Pujahari, and the second author~\cite{OPR} obtained an effective version of Wright's expansion and used it to establish the log-concavity of $p_2(n)$ for $n\ge12$.

MacMahon's proposed product was eventually shown to be false in general, with the first failure occurring at the coefficient of $q^6$ for solid partitions.  
Atkin--Bratley--Macdonald--McKay~\cite{ABMM} computed
\begin{equation}\label{eq:macmahon}
\sum_{n=0}^\infty p_3(n)q^n
=1+q+4q^2+10q^3+26q^4+59q^5+140q^6+\cdots,
\end{equation}
whereas $[q^6]\mathcal M_3(q)=141$. 
More generally, $[q^6]\mathcal M_d(q)$ exceeds $p_d(6)$ by $\binom{d+1}{4}$ for $d\ge3$; see~\cite[Eq.~(9)]{ABMM}. 
Amanov--Yeliussizov~\cite[Corollary~5.5]{AY} later showed that $\mathcal M_d(q)$ is instead the generating function for $d$-dimensional partitions weighted by a statistic called \emph{corner-hook volume}.

The asymptotic growth of higher-dimensional partitions has been studied through both rigorous bounds and numerical computations.
Bhatia--Prasad--Arora~\cite{BPA} established that
\[
\log p_d(n)\asymp_d n^{d/(d+1)}
\]
for each fixed $d$.
These estimates give positive finite lower and upper bounds for 
$\log p_d(n)n^{-d/(d+1)}$, but do not establish its convergence as $n\to\infty$.
For solid partitions, Mustonen--Rajesh~\cite{MR} obtained the Monte Carlo estimate $1.79\pm0.01$ for the leading coefficient $\alpha_3$. 
Based on exact enumeration, Balakrishnan--Govindarajan--Prabhakar~\cite{BGP} conjectured that the leading asymptotics agree with those of MacMahon's numbers.
However, the Monte Carlo estimate $1.822\pm0.001$ reported by Destainville--Govindarajan~\cite{DG} suggested a different leading coefficient.
On the rigorous side, Dai--Prymak--Shadrin--Temlyakov--Tikhonov~\cite[Theorem~1.5]{DPSTT} obtained explicit dimension dependent
bounds. 
For solid partitions, their estimates imply
\[
1.2526<\frac{\log p_3(n)}{n^{3/4}}<17.5282
\]
for all sufficiently large $n$.
Yeliussizov~\cite[Theorem~1.1]{Yel} sharpened these bounds,
obtaining, in particular,
\[
1.2797<\frac{\log p_3(n)}{n^{3/4}}<4.0799
\]
for all sufficiently large $n$.
Oganesyan~\cite[Theorem~1]{Oganesyan} obtained an upper bound with a dimension independent constant, valid for sufficiently large $n$ relative to the dimension.
See also Pohoata--Zakharov~\cite{PZ} for asymptotic results on boxed partitions as the dimension tends to infinity.
More recently, Mondal~\cite{Mondal} reported Monte Carlo estimates for the leading coefficients in dimensions $d=3,4,5,6$, namely
\[
1.8196\pm0.0019,\qquad
1.7215\pm0.0045,\qquad
1.6521\pm0.0059,\qquad
1.652\pm0.021,
\]
respectively.

The results above reflect decades of attempts to determine the leading asymptotic behavior of higher-dimensional partitions, or to narrow the range of possible leading constants.
Each of these investigations has contributed to our understanding of their asymptotic growth as viewed through the lenses of combinatorics, statistical mechanics, and numerical computation.
Despite all these progress, the existence of a leading asymptotic constant has remained open in every dimension $d\ge3$.
In particular, for solid partitions, it has long been conjectured that there exists a constant $c>0$ such that
\[
\lim_{n\to\infty}\frac{\log p_3(n)}{n^{3/4}}=c.
\]
All of these numerical estimates assume the existence of this limit and the corresponding limits in higher-dimensions.

We resolve this conjecture by proving the following theorem.

\begin{theorem}\label{stmt:1}
For every integer $d\ge3$, there is a constant $\alpha_d>0$ such that
\[
\lim_{n\to\infty}\frac{\log p_d(n)}{n^{d/(d+1)}}=\alpha_d.
\]
Moreover, 
\[
\alpha_d=(d+1)
\left(\frac{A_d}{d^d}\right)^{1/(d+1)}
\]
for a constant $A_d$ in the range
\[
0<\frac{d^d}{(d+1)!}\left(\log2+\frac{\log(3/2)}{3^d}\right)^{d+1}
\le A_d\le d^d\zeta(d+1)<\infty.
\]
\end{theorem}
\begin{rmk}
The key ideas involve geometry and a powerful philosophy from probability theory called the large deviations principle.
    The authors anticipate that these methods will be useful for more problems in integer partition theory and combinatorics. For this reason, before proceeding to the proofs, we summarize the key ideas in Section~\ref{S12}. In particular, we highlight the geometry behind the method with analogies for lower-dimensional partitions, including pictures.
\end{rmk}

\subsection{Sketch of the main ideas}\label{S12}

Our proof also gives an explicit characterization of the leading constant in terms of limiting free energies in Theorem~\ref{thm:supp}.

The first reduction is a classical Tauberian-theoretic idea. As for classical sequences like $p(n)$, one can derive coefficient
asymptotics from generating function asymptotics (when, for sequences like ours, there is no oscialliation, or better, monotonicity); see, e.g. Hardy and Ramanujan~\cite[\S4.7]{HRT}.

To state these results, set $[M]:=\{1,\ldots,M\}$ and define the \emph{partition generating function}  and the truncated version which we call the \emph{boxed partition generating function} respectively, for $M\in\N$ and $t>0$:
\begin{equation}\label{def: Z_d}
Z_d(t)\coloneqq\sum_{n=0}^{\infty}p_d(n)e^{-nt},
\qquad
Z_{d,M}(t)\coloneqq\sum_{I\subseteq[M]^{d+1}\ \mathrm{ideal}}e^{-|I|t}.  
\end{equation}

The key analytic result we use to derive Theorem~\ref{stmt:1} is the following.
\begin{theorem}\label{thm:supp}
For every integer $d\ge3$, there is a constant $A_d$ such that
\begin{equation}\label{def:a_d}
\lim_{t\searrow0}t^d\log Z_d(t)=A_d,    
\end{equation}
and
\[
0<\frac{d^d}{(d+1)!}\left(\log2+\frac{\log(3/2)}{3^d}\right)^{d+1}
\le A_d\le d^d\zeta(d+1)<\infty.
\]
Moreover, for every $s>0$, the limiting boxed free energy
\begin{equation}\label{def:b(s)}
b_d(s)\coloneqq
\lim_{M\to\infty}\frac{1}{M^d}
\log Z_{d,M}(s/M)   
\end{equation}
exists, and
\[
A_d=\lim_{R\to\infty}R^d b_d(R)
=\sup_{R>0}R^d b_d(R).
\]
\end{theorem}

\begin{rmk}
The above upper and lower bounds on $A_d$ follow from estimates of Yeliussizov~\cite[Theorem~1.1]{Yel}.
However, the existence of the limit
\[
\lim_{n\to\infty}{\log p_d(n)\over n^{d/(d+1)}}
\]
was explicitly identified as an open problem by him~\cite[Remark~2]{Yel}.
\end{rmk}

\begin{corollary}\label{cor:constant}
The constant $\alpha_d$ in Theorem~\ref{stmt:1} is given by
\[
\alpha_d=(d+1)
\left(\frac{A_d}{d^d}\right)^{1/(d+1)}.
\]
\end{corollary}

\begin{rmk}
For comparison, the coefficients $m_d(n)\coloneqq[q^n]\mathcal M_d(q)$ of MacMahon's product satisfy (see \cite{BGP}):
\[
\lim_{n\to\infty}
\frac{\log m_d(n)}{n^{d/(d+1)}}
=(d+1)\left(\frac{\zeta(d+1)}{d^d}\right)^{1/(d+1)}.
\]
For $d=3$, this constant is $1.7898\ldots$.   
\end{rmk}

\begin{figure}[htbp]
\centering
\begin{tikzpicture}[x=0.38cm,y=0.38cm,>=stealth,font=\small]

\foreach \i/\h in {0/8,1/8,2/7,3/4,4/4,5/4,6/2,7/1} {
  \foreach \j in {1,...,\h} {
    \filldraw[fill=blue!20,draw=white,line width=0.3pt]
      (\i,{\j-1}) rectangle ++(1,1);
  }
}

\draw[blue!55!black,thick]
  (0,8)--(1,8)--(2,8)--(2,7)--(3,7)--(3,4)
  --(4,4)--(5,4)--(6,4)--(6,2)--(7,2)--(7,1)
  --(8,1)--(8,0);

\draw[gray] (-4.4,4.4)--(4.4,-4.4);
\node[gray,rotate=-45,above] at (-2.7,2.7)
  {diagonal base};

\draw[->,violet] (-3,3)--(2,8);
\draw[->,violet] (-1.5,1.5)--(3,6);
\draw[->,violet] (0,0)--(4,4);
\draw[->,violet] (1.5,-1.5)--(6,3);
\draw[->,violet] (3,-3)--(7,1);

\draw[->,gray] (0,0)--(8.7,0);
\draw[->,gray] (0,0)--(0,8.7);
\node[blue!55!black,align=center] at (7.4,7)
  {stepped\\boundary};
\draw[blue!55!black] (6.7,6.1)--(4.9,4);

\draw[->] (11,3.3)--(17,3.3);
\node[align=center] at (14,1.9)
  {height function\\ and area};

\begin{scope}[shift={(28,1.5)},xscale=1.5,yscale=0.55]
  \fill[blue!15]
    (-4,8)--(-3.5,9)--(-3,10)--(-2.5,9)--(-2,10)
    --(-0.5,7)--(0,8)--(0.5,9)--(1,10)--(2,8)
    --(2.5,9)--(3,8)--(3.5,9)--(4,8)
    --(0,0)--cycle;

  \draw[blue!55!black,thick]
    (-4,8)--(-3.5,9)--(-3,10)--(-2.5,9)--(-2,10)
    --(-0.5,7)--(0,8)--(0.5,9)--(1,10)--(2,8)
    --(2.5,9)--(3,8)--(3.5,9)--(4,8);

  \draw[gray,dashed] (-4,8)--(0,0)--(4,8);
  \draw[->] (-4.6,0)--(4.6,0);
  \draw[->] (-4.5,0)--(-4.5,11.7);

  \node[below] at (0,-0.5)
    {diagonal base};
  \node[rotate=90] at (-5.3,6) {height};
  \node[blue!55!black] at (2.5,10.7) {ideal};
  \node[gray] at (2.9,1.4) {empty ideal};
  \draw[gray] (2.3,1.9)--(1.3,2.6);
  \node[blue!55!black,align=center] at (-0.3,5.3)
    {\scriptsize{area between}\\ \scriptsize{the two graphs}};
\end{scope}
\end{tikzpicture}

\caption{The Young diagram of an ordinary partition and its height function.}
\label{fig:height-representation}
\end{figure}
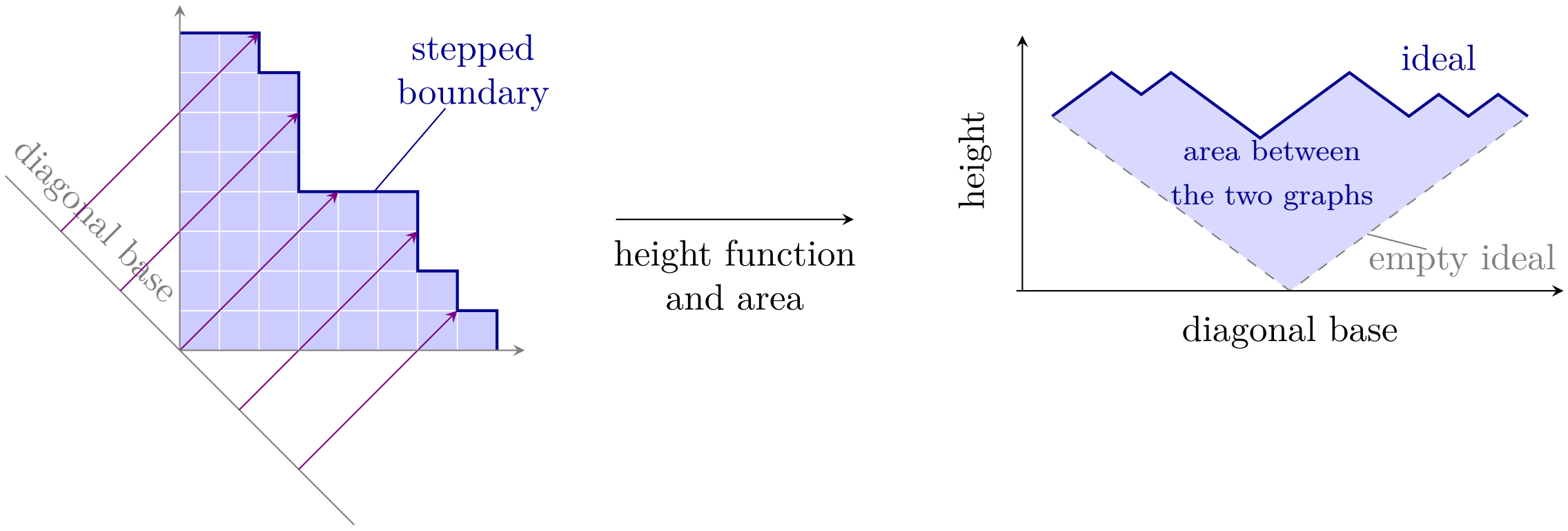

We now give a brief idea of our proof in the special case when $d=3$.
We first consider ideals contained in $[M]^4$. 
Replacing the lattice points of each ideal by unit cubes gives a stepped upper boundary called the \emph{shape} of the partition diagram (cf. Figure~\ref{fig:height-representation} in the analogous case of ordinary one-dimensional partitions). 
We describe this boundary by recording its height along lines parallel to $(1,1,1,1)$ in Section~\ref{sec: heights and volume}. 
After rescaling lengths by $1/M$, these height functions are defined on a
common three-dimensional domain.
A uniform limit of these rescaled height functions as $M\to\infty$ is called a \emph{profile} and describes the large-scale shape of the diagram. 
The four-dimensional volume is recovered by integrating the difference between the profile and the height function corresponding to the empty ideal over the three-dimensional base.
Figure~\ref{fig:height-representation} illustrates the same construction
for ordinary partitions, where the corresponding integral gives the area.

The asymptotic for $Z_{3,M}(s/M)$ comes from counting diagrams whose rescaled height functions approximate a prescribed profile.
Many different diagrams can approximate the same profile.
To measure their abundance, we take the logarithm of their number and divide by $M^3$, followed by enlarging the box and then sending the allowed error in the profile to zero.
The resulting quantity is the \emph{entropy} of the profile.
The large deviations principle~\cite[Theorem~8.5]{Lammers} (for a general background on large deviations, see~\cite{DZ}) gives upper and lower bounds for the number of such diagrams.
In probabilistic language, it gives a measure of how rare a specified family of shapes is when a diagram is chosen uniformly at random from all diagrams in the box.

The contribution to $Z_{3,M}(s/M)$ from diagrams approximating a given profile depends both on their number and on their volumes.
Write $\varepsilon(f)$ for the entropy of a profile $f$ and $V(f)$ for its enclosed volume in the unit box.
The number of diagrams near $f$ is roughly $e^{M^3\varepsilon(f)}$, while each has volume approximately $M^4V(f)$. 
At $t=s/M$, its weight is therefore approximately $e^{-sM^3V(f)}$. 
Thus the total contribution from diagrams near $f$ is roughly
\[
e^{M^3(\varepsilon(f)-sV(f))}.
\]
The dominant contribution consequently comes from profiles maximizing $\varepsilon(f)-sV(f)$.
The large deviations principle and Varadhan's lemma~\cite{Varadhan} make this argument rigorous and give the limiting boxed free energy $b_3(s)$ as the supremum of this expression over all admissible profiles.

For plane partitions, Cohn--Larsen--Propp~\cite{CLP} used entropy methods to determine the limiting shape in a box, while Cerf--Kenyon~\cite{CK} proved a large deviations principle and determined the limiting shape at fixed volume.
Our probabilistic input is Sheffield's large deviations principle with fixed boundary conditions~\cite[\S7.3.2]{Sheffield}, in the height function model considered by Lammers~\cite[Theorem~8.5]{Lammers}, which applies in every fixed dimension $d\ge2$.
The passage to a volume weight is an application of Varadhan's lemma, also used by Sheffield~\cite[\S7.3.3]{Sheffield}.
We state the needed large deviations principle and derive the limiting boxed free energy in Section~\ref{sec:ldp}.

To pass from boxed to unrestricted partitions, we use the corner coordinates of Amanov--Yeliussizov~\cite{AY}.
For a $d$-dimensional partition $\pi$, define its \emph{corner counts}, which we call \emph{deficits}, by
\begin{equation}\label{def:deficit}
 a_{\boldsymbol i}
 \coloneqq\pi_{\boldsymbol i}
   -\max_{1\le r\le d}\pi_{\boldsymbol i+e_r},
 \qquad \boldsymbol i\in\mathbb N^d,
\end{equation}
where $e_r$ is the $r$th standard basis vector.
Our argument uses two truncations with different choices of the height coordinate, retaining the discarded information at each step in Section~\ref{sec: truncation argument}.
We first take the fourth coordinate as height and erase the corner coordinates outside the base box $[M]^3$, recording them in a separate array.
Reconstruction gives a smaller diagram whose first three coordinates are bounded by $M$. 
We then take the first coordinate as height and repeat the construction. 
This bounds the fourth coordinate while preserving the previous bounds, producing a diagram contained in $[M]^4$. 
Reversing the two steps recovers the original diagram from the boxed diagram and the two recorded arrays, so this correspondence is injective. 
The weighted counts of these arrays are controlled by explicit products. Proposition~\ref{lem:ineq Z_d Z_d,M} makes this truncation argument precise for every fixed dimension $d\ge3$ and allows us to complete the proof of Theorem~\ref{thm:supp}.

Finally, a probabilistic estimate for the size of a random partition
allows us to deduce the asymptotic behavior of $p_d(n)$ from that
of $Z_d(t)$.

The paper is organized as follows.
In Section~\ref{Sec: Corner counts}, we recall some basic properties of corner counts and establish bounds for the partition generating function.
We then introduce the height function description of boxed partitions in Section~\ref{sec: heights and volume} and prove an identity relating their size to the volume of the rescaled height functions.
In Section~\ref{sec:ldp}, we use the large deviations principle to prove the existence of the limiting boxed free energy and derive its variational formula.
We next compare boxed and unrestricted partition generating functions using our truncation argument and complete the proof of Theorem~\ref{thm:supp} in Section~\ref{sec: truncation argument}.
The final section contains the proofs of Theorem~\ref{stmt:1} and Corollary~\ref{cor:constant}.

\smallskip
\paragraph{\textbf{AI Declaration:} 
While the final proofs and the manuscript are human generated, the initial ideas of the approach were inspired by output from ChatGPT.
We have also used it for assistance in writing LaTex code for figures and proofreading a draft of the manuscript.
}

\section{Corner counts and elementary bounds}\label{Sec: Corner counts}

In this section, we recall some basic properties of corner counts and establish elementary upper and lower bounds for the generating function $Z_d(t)$. 
Throughout the remainder of the paper, we fix the dimension $d\ge3$.

The following bijection and reconstruction formula are due to Amanov--Yeliussizov~\cite[\S3]{AY}.

\begin{lemma}\label{lem:corner counts reconstruction}
The map $\pi\mapsto a$ defined by \eqref{def:deficit} is a bijection between $d$-dimensional partitions and finitely supported arrays $a\colon\mathbb N^d\to\mathbb N_0$. 
Its inverse sends $a$ to the unique $d$-dimensional partition $\pi$ satisfying
\[
 \pi_{\boldsymbol i}=a_{\boldsymbol i}+\max_{1\le r\le d}\pi_{\boldsymbol i+e_r}.
\]
Moreover, this inverse is monotone: if $a'\le a$ coordinatewise, then the corresponding $d$-dimensional partitions satisfy $\pi'\le\pi$ coordinatewise.
\end{lemma}

\begin{proof}
To prove monotonicity, suppose $a'\le a$ coordinatewise and choose $M$ so that both supports are contained in $[M]^d$.
The corresponding partitions vanish outside $[M]^d$.
Descending induction on $i_1+\cdots+i_d$ then gives
\[
\begin{aligned}
\pi'_{\boldsymbol i}&=a'_{\boldsymbol i}+\max_{1\le r\le d}\pi'_{\boldsymbol i+e_r}\\
&\le a_{\boldsymbol i}+\max_{1\le r\le d}\pi_{\boldsymbol i+e_r}=\pi_{\boldsymbol i}.
\end{aligned}
\]
\end{proof}

For a $d$-dimensional partition $\pi$ with deficit array $a$, define the {\it weighted size} of $a$ by
\begin{equation}\label{def:T}
 T(a)\coloneqq\sum_{\boldsymbol i\in\mathbb N^d}(i_1+\cdots+i_d)a_{\boldsymbol i}.
\end{equation}

\begin{lemma}\label{lem: Yel bound}
If $a$ is the deficit array of a $d$-dimensional partition $\pi$, then $T(a)\le d|\pi|$.
\end{lemma}

\begin{proof}
By \eqref{def:deficit} and finite support,
\[
 \sum_{\boldsymbol i\in\mathbb N^d} i_1a_{\boldsymbol i}
 \le \sum_{\boldsymbol i\in\mathbb N^d}i_1\bigl(\pi_{\boldsymbol i}-\pi_{\boldsymbol i+e_1}\bigr)=|\pi|,
\]
where the equality follows by telescoping in $i_1$. 
The same argument can be used for the weights $i_2,\ldots,i_d$; these inequalities also follow from Yeliussizov~\cite[Lemma~5.2]{Yel}.
Adding the $d$ inequalities proves the lemma. 
\end{proof}

\begin{proposition}\label{prp:bounds Z log}
The series $Z_d(t)$ converges for every $t>0$, and
\[
 0\le \log Z_d(t)\le d^d\zeta(d+1)t^{-d}.
\]
Moreover,
\[
\liminf_{t\searrow0} t^d\log Z_d(t)\ge \frac{d^d}{(d+1)!}\left(\log2+\frac{\log(3/2)}{3^d}\right)^{d+1}.
\]
\end{proposition}

\begin{proof}
By Lemmas~\ref{lem:corner counts reconstruction} and~\ref{lem: Yel bound},
\begin{equation*}
 Z_d(t)=\sum_\pi e^{-|\pi|t}\le\sum_a e^{-{T(a)\over d}t},
\end{equation*}
where the second sum runs over all finitely supported arrays
$a\colon\mathbb N^d\to\mathbb N_0$.
It follows from the monotone convergence theorem and the summation of the respective geometric series that
\begin{equation*}
\begin{aligned}
 \sum_a e^{-{T(a)\over d}t}
 &=\lim_{M\to\infty}
   \sum_{\operatorname{supp}(a)\subseteq[M]^d}e^{-{T(a)\over d}t}\\
 &=\lim_{M\to\infty}
   \prod_{\boldsymbol i\in[M]^d}
   \left(1-e^{-{|\boldsymbol i|_1\over d}t}\right)^{-1},
\end{aligned}
\end{equation*}
where $|\boldsymbol i|_1=i_1+\cdots+i_d$.
Moreover, $Z_d(t)\ge1$ since the empty partition contributes $1$.
Using the Taylor expansion
\begin{equation}\label{eq:log expansion}
 \log(1-x)=-\sum_{r=1}^\infty\frac{x^r}{r},\qquad 0<x<1,
\end{equation}
we have
\[
 \begin{aligned}
 \log\prod_{\boldsymbol i\in[M]^d}\biggl(1-e^{-{|\boldsymbol i|_1\over d}t}\biggr)^{-1}
 &=\sum_{r=1}^\infty\frac1r\left(\sum_{i_1=1}^{M}e^{-{i_1\over d}rt}\right)\cdots
       \left(\sum_{i_d=1}^{M}e^{-{i_d\over d}rt}\right)\\
 &\le\sum_{r=1}^\infty\frac{1}{r(e^{rt/d}-1)^d}
 \le\frac{d^d}{t^d}\zeta(d+1),
 \end{aligned}
\]
where the last inequality follows from $e^x-1\ge x$ for $x>0$.
Letting $M\to\infty$, we obtain
\[
 1\le Z_d(t)\le e^{d^d\zeta(d+1)t^{-d}},\qquad t>0.
\]
This proves the first part of the proposition.

For the second part, Yeliussizov~\cite[Theorem~4.4]{Yel} proved that
\[
\liminf_{n\to\infty}
\frac{\log\Bigl(\sum_{k=0}^n p_d(k)\Bigr)}{n^{d/(d+1)}}
\ge c,
\]
where
\[
c\coloneqq
\frac{d+1}{(d+1)!^{1/(d+1)}}
\left(\log2+\frac{\log(3/2)}{3^d}\right).
\]
For every integer $n\ge0$ and $t>0$, we have
\[
Z_d(t)\ge e^{-nt}\sum_{k=0}^n p_d(k).
\]
Taking
\[
n=\left\lfloor
\left(\frac{dc}{(d+1)t}\right)^{d+1}
\right\rfloor
\]
and letting $t\searrow0$, we obtain
\[
\liminf_{t\searrow0}t^d\log Z_d(t)
\ge \frac{d^dc^{d+1}}{(d+1)^{d+1}}
=
\frac{d^d}{(d+1)!}
\left(\log2+\frac{\log(3/2)}{3^d}\right)^{d+1},
\]
completing the proof.

\end{proof}

\section{Height functions and volume}\label{sec: heights and volume}

In this section, we develop the height function description of boxed partitions viewed as order ideals. 
This provides the framework for applying the large deviations principle in Section~\ref{sec:ldp}.

Let $e_1,\ldots,e_{d+1}$ be the standard basis vectors of $\mathbb R^{d+1}$, and write $\mathbf 1\coloneqq(1,\ldots,1)$ for the vector in $\R^{d+1}$ with all entries equal to $1$.
Define
\[
 H\coloneqq\left\{x\in\mathbb R^{d+1}:x_1+\cdots+x_{d+1}=0\right\},
\]
and for $r\in\{1,\ldots,d+1\}$, set
\[
 g_r\coloneqq e_r-\frac{1}{d+1}\mathbf 1,\qquad
 X\coloneqq\mathbb Zg_1+\cdots+\mathbb Zg_d.
\]
The vectors $g_1,\ldots,g_d$ form a lattice basis of $X$, and $g_{d+1}=-\sum_{r=1}^{d} g_r$. 
We normalize the Lebesgue measure $\lambda$ on $H$ so that $X$ has covolume one.
Define
\[
h_0(x)\coloneqq-(d+1)\min_{1\le r\le d+1}x_r,\qquad
\operatorname{span}(x)\coloneqq \max_{1\le r\le d+1}x_r-\min_{1\le r\le d+1}x_r,
\]
and
\begin{equation*}
D\coloneqq\{x\in H:\operatorname{span}(x)<1\},\qquad
D_M\coloneqq\{x\in X:\operatorname{span}(x)<M\}.
\end{equation*}
In particular, $D$ is the interior of a convex polytope and its boundary has $\lambda$-measure zero.

A \emph{height function} is a function $h\colon X\to\mathbb Z$ satisfying
\begin{equation}\label{def: height}
 h(0)\in (d+1)\mathbb Z,\qquad h(x+g_r)-h(x)\in\{-d,1\},
\end{equation}
for $x\in X$ and $1\le r\le d+1$. 
Write $\Omega$ for the set of all such functions and
\[
\Omega_M\coloneqq\{h\in\Omega:h(x)=h_0(x)\text{ for all }x\in X\setminus D_M\}.
\]
These are precisely the height functions of the generalized honeycomb dimer model considered by Lammers~\cite[\S2.2]{Lammers}.
The correspondence between surfaces and height functions is developed by Linde--Moore--Nordahl~\cite[\S2]{LMN}.  
We now present the correspondence in our setting and give an explicit
construction of the bijection for completeness.

\begin{lemma}\label{lem:bijection ideal height}
There is a bijection $I\mapsto h_I$ from the set of ideals $I\subseteq[M]^{d+1}$ onto $\Omega_M$ such that
\begin{equation*}
 |I|=\frac{1}{d+1}\sum_{x\in X}\big(h_I(x)-h_0(x)\big).
\end{equation*}
\end{lemma}

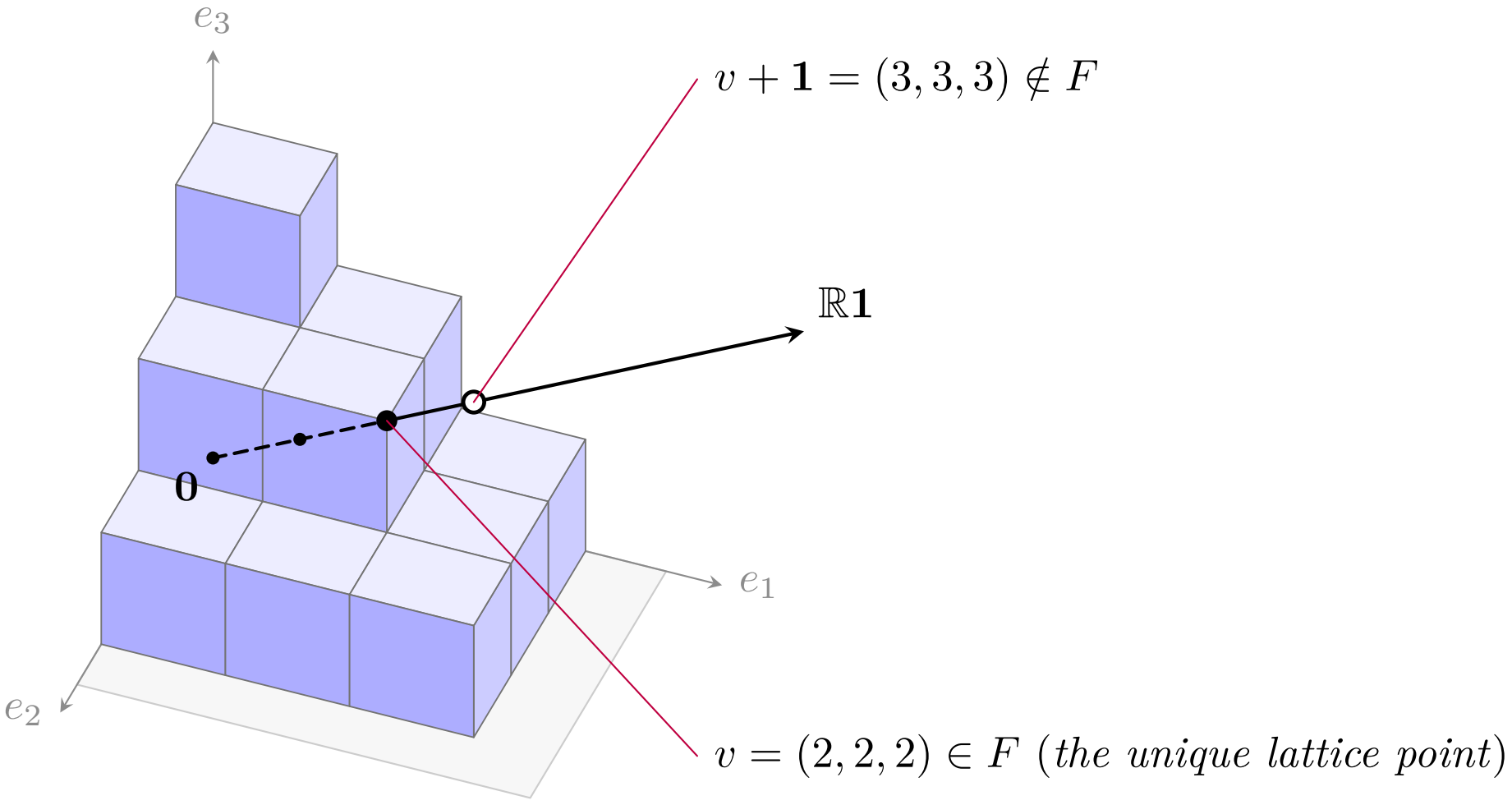
\begin{figure}[htbp]
\centering
\begin{tikzpicture}[
  x={(1cm,-.25cm)}, y={(-.3cm,-.5cm)}, z={(0cm,.9cm)},
  line join=round, line cap=round, >=stealth,
  every node/.style={font=\small}]
  \path[fill=black!3,draw=black!20]
    (0,0,0)--(3.65,0,0)--(3.65,3.65,0)--(0,3.65,0)--cycle;
  \draw[->,black!45] (0,0,0)--(4.1,0,0) node[right] {$e_1$};
  \draw[->,black!45] (0,0,0)--(0,4.1,0) node[left] {$e_2$};
  \draw[->,black!45] (0,0,0)--(0,0,3.65) node[above] {$e_3$};
  \path[draw=black!55,fill=blue!20,line width=.35pt] (3,0,0)--(3,1,0)--(3,1,1)--(3,0,1)--cycle;
  \path[draw=black!55,fill=blue!7,line width=.35pt] (2,0,1)--(3,0,1)--(3,1,1)--(2,1,1)--cycle;
  \path[draw=black!55,fill=blue!20,line width=.35pt] (2,0,1)--(2,1,1)--(2,1,2)--(2,0,2)--cycle;
  \path[draw=black!55,fill=blue!7,line width=.35pt] (1,0,2)--(2,0,2)--(2,1,2)--(1,1,2)--cycle;
  \path[draw=black!55,fill=blue!20,line width=.35pt] (1,0,2)--(1,1,2)--(1,1,3)--(1,0,3)--cycle;
  \path[draw=black!55,fill=blue!7,line width=.35pt] (0,0,3)--(1,0,3)--(1,1,3)--(0,1,3)--cycle;
  \path[draw=black!55,fill=blue!20,line width=.35pt] (3,1,0)--(3,2,0)--(3,2,1)--(3,1,1)--cycle;
  \path[draw=black!55,fill=blue!32,line width=.35pt] (0,1,2)--(1,1,2)--(1,1,3)--(0,1,3)--cycle;
  \path[draw=black!55,fill=blue!7,line width=.35pt] (2,1,1)--(3,1,1)--(3,2,1)--(2,2,1)--cycle;
  \path[draw=black!55,fill=blue!7,line width=.35pt] (0,1,2)--(1,1,2)--(1,2,2)--(0,2,2)--cycle;
  \path[draw=black!55,fill=blue!20,line width=.35pt] (2,1,1)--(2,2,1)--(2,2,2)--(2,1,2)--cycle;
  \path[draw=black!55,fill=blue!32,line width=.35pt] (0,2,1)--(1,2,1)--(1,2,2)--(0,2,2)--cycle;
  \path[draw=black!55,fill=blue!7,line width=.35pt] (1,1,2)--(2,1,2)--(2,2,2)--(1,2,2)--cycle;
  \path[draw=black!55,fill=blue!7,line width=.35pt] (0,2,1)--(1,2,1)--(1,3,1)--(0,3,1)--cycle;
  \path[draw=black!55,fill=blue!32,line width=.35pt] (1,2,1)--(2,2,1)--(2,2,2)--(1,2,2)--cycle;
  \path[draw=black!55,fill=blue!32,line width=.35pt] (0,3,0)--(1,3,0)--(1,3,1)--(0,3,1)--cycle;
  \path[draw=black!55,fill=blue!7,line width=.35pt] (1,2,1)--(2,2,1)--(2,3,1)--(1,3,1)--cycle;
  \path[draw=black!55,fill=blue!20,line width=.35pt] (3,2,0)--(3,3,0)--(3,3,1)--(3,2,1)--cycle;
  \path[draw=black!55,fill=blue!32,line width=.35pt] (1,3,0)--(2,3,0)--(2,3,1)--(1,3,1)--cycle;
  \path[draw=black!55,fill=blue!7,line width=.35pt] (2,2,1)--(3,2,1)--(3,3,1)--(2,3,1)--cycle;
  \path[draw=black!55,fill=blue!32,line width=.35pt] (2,3,0)--(3,3,0)--(3,3,1)--(2,3,1)--cycle;
  \draw[densely dashed,thick] (0,0,0)--(2,2,2);
  \draw[thick,->] (2,2,2)--(6.8,6.8,6.8);
  \fill (0,0,0) circle (1.5pt);
  \fill (1,1,1) circle (1.5pt);
  \fill (2,2,2) circle (2.4pt);
  \draw[fill=white,line width=.9pt] (3,3,3) circle (2.4pt);
  \node[below left,inner sep=3pt] at (0,0,0) {$\boldsymbol{0}$};
  \coordinate (v) at (2,2,2);
  \coordinate (next) at (3,3,3);
  \node[anchor=west] (vlabel) at ([xshift=25mm,yshift=-27mm]v)
    {$v=(2,2,2)\in F$ (\emph{the unique lattice point})};
  \node[anchor=west] (nextlabel) at ([xshift=18mm,yshift=26mm]next)
    {$v+\mathbf1=(3,3,3)\notin F$};
  \draw[purple, thin] (v)--(vlabel.west);
  \draw[purple, thin] (next)--(nextlabel.west);
  \node[above right,inner sep=3pt] at (6.8,6.8,6.8)
    {$\mathbb R\mathbf1$};
\end{tikzpicture}
\caption{A plane partition and the line $\mathbb R\mathbf1$ corresponding to $x=\boldsymbol{0}$.}
\label{fig:diagonal-point}
\end{figure}

\begin{proof}
We first construct the height function associated with an ideal $I\subseteq[M]^{d+1}$. 
Put
\begin{equation}\label{def: F_0}
F_0\coloneqq\left\{u\in\mathbb Z^{d+1}:\min_{1\le r\le {d+1}}u_r\le0\right\},\qquad
F\coloneqq F_0\cup I.    
\end{equation}
Then $F$ is an order ideal in $\mathbb Z^{d+1}$. Since $F_0\subseteq F$ and $F\setminus F_0=I$ is finite, it follows that for each $x\in X$ there is a unique lattice point $v\in F\cap(x+\mathbb R\mathbf 1)$ such that $v+\mathbf 1\notin F$ (see Figure~\ref{fig:diagonal-point} for a plane partition example). 
Consequently,
\begin{equation}\label{equiv: line def v}
 F\cap(x+\mathbb R\mathbf 1)=\{v-k\mathbf 1:k\in\mathbb Z_{\ge0}\}.
\end{equation}
Write $v=(v_1,\ldots,v_{d+1})$ and define
\[
h_I(x)\coloneqq v_1+\cdots+v_{d+1}.
\]
Clearly, $h_I(0)\in (d+1)\mathbb Z$. 
Fix $x\in X$ and let $v\in F$ be the unique lattice point in \eqref{equiv: line def v}. 
Then
\[
 v+e_r\in x+g_r+\mathbb R\mathbf 1,\qquad
 v+e_r-\mathbf 1\le v,\qquad v+\mathbf 1\notin F.
\]
By the order ideal property of $F$,
\[
 v+e_r-\mathbf 1\in F,\qquad v+e_r+\mathbf 1\notin F.
\]
Hence either $v+e_r-\mathbf 1$ or $v+e_r$ is the unique lattice point associated with $x+g_r$ in \eqref{equiv: line def v}, and therefore
\[
 h_I(x+g_r)-h_I(x)\in\{-d,1\}.
\]
Note that for each $x\in X$ and the associated $v\in F\cap(x+\mathbb R\mathbf 1)$, we have $\operatorname{span}(x)=\operatorname{span}(v)$. 
Also, every point in $I\subseteq[M]^{d+1}$ has span at most $M-1$. 
Hence for $x\in X\setminus D_M$, the associated $v$ must be in $F_0$ satisfying
\begin{equation*}
 v=x-\min_{1\le r\le {d+1}}x_r\,\mathbf 1.
\end{equation*}
Since $\sum_{1\le r\le {d+1}}x_r=0$, we obtain $h_I(x)=h_0(x)$ for all such $x$. Thus, $h_I\in\Omega_M$.

To prove surjectivity, fix $h\in\Omega_M$ and define the projection map $p\colon\mathbb R^{d+1}\to H$ by
\[
p(u)\coloneqq u-\frac{1}{d+1}\sum_{1\le r\le d+1}u_r\,\mathbf 1.
\]
Since $p(u+e_r)=p(u)+g_r$, the height conditions \eqref{def: height} imply
\begin{equation}\label{eq:congr hp}
 h(p(u))\equiv\sum_{1\le r\le d+1}u_r\pmod {d+1},\qquad u\in\mathbb Z^{d+1}.
\end{equation}
Define
\[
F_h\coloneqq\left\{u\in\mathbb Z^{d+1}:\sum_{1\le r\le d+1}u_r\le h(p(u))\right\}.
\]
It is easy to see that $F_h$ is an order ideal in $\mathbb Z^{d+1}$ and $F_0\subseteq F_h$. 
Denote
\[
I\coloneqq F_h\setminus F_0.
\]
Assume that there is a $u\in I$ such that $u_r>M$ for some $r$. 
Let $w\in\mathbb Z^{d+1}$ be the element given by $w_r=u_r$ and $w_s=1$, for $s\ne r$. Then $w\le u$ and by the order ideal property, we have $w\in F_h$. 
But $\operatorname{span}(w)=u_r-1\ge M$, and hence
\[
 h(p(w))=h_0(p(w))=\sum_{1\le s\le d+1}w_s-d-1<\sum_{1\le s\le d+1}w_s,
\]
contradicting the fact that $w\in F_h$. 
Therefore, $I\subseteq[M]^{d+1}$ and $I$ is an order ideal in $[M]^{d+1}$. 
To show that
\[
 h_I=h,
\]
fix $x\in X$ and choose $u\in\mathbb Z^{d+1}$ with $p(u)=x$. Set
\[
 k:=\frac{1}{d+1}\bigg(h(x)-\sum_{1\le r\le d+1}u_r\bigg),
\]
which is in $\mathbb Z$ by \eqref{eq:congr hp}, and consider the point $v=u+k\mathbf 1$ in $x+\mathbb R\mathbf 1$. 
We have
\[
p(v)=p(v+\mathbf 1)=x,\qquad h(x)=\sum_{1\le r\le d+1}v_r.
\]
Hence $v\in F_h$ and $v+\mathbf 1\notin F_h$. 
Since $F_h=F_0\cup I$, the height function associated with the ideal $I$ satisfies $h_I(x)=h(x)$.

Now suppose $I_1,I_2\subseteq[M]^{d+1}$ are order ideals such that $h_{I_1}=h_{I_2}$. 
Fix $x\in X$ and for $j\in\{1,2\}$, let
\[
 v_j\in(F_0\cup I_j)\cap(x+\mathbb R\mathbf 1)
\]
be the unique lattice point in \eqref{equiv: line def v}. 
Then $v_1-v_2=k\mathbf 1$ for some $k\in\mathbb Z$. 
By the definition of $h_{I_j}$, we must have $k=0$ and $v_1=v_2$. 
It therefore follows from \eqref{equiv: line def v} that
\begin{equation*}
(F_0\cup I_1)\cap(x+\mathbb R\mathbf 1)=(F_0\cup I_2)\cap(x+\mathbb R\mathbf 1),
\end{equation*}
for every $x\in X$ and hence $I_1=I_2$, which proves injectivity.

It remains to prove that
\[
 |I|=\frac{1}{d+1}\sum_{x\in X}\big(h_I(x)-h_0(x)\big).
\]
To this end, fix $x\in X$. 
Let $v_0\in F_0\cap(x+\mathbb R\mathbf 1)$ and $v\in(F_0\cup I)\cap(x+\mathbb R\mathbf 1)$ be the unique lattice points in \eqref{equiv: line def v}. 
Then
\[
 v=v_0+k_x\mathbf 1=x-\min_{1\le r\le d+1}x_r\,\mathbf 1+k_x\mathbf 1,
\]
for some $k_x\in\mathbb Z_{\ge0}$, and
\[
I\cap(x+\mathbb R\mathbf 1)=\left\{v-k\mathbf 1:0\le k<\min_{1\le r\le d+1}v_r\right\}
=\{v_0+k\mathbf 1:1\le k\le k_x\}.
\]
Thus,
\[
 I=\bigsqcup_{x\in X}\{v_0+k\mathbf 1:1\le k\le k_x\}.
\]
Moreover,
\[
 h_I(x)-h_0(x)=\sum_{1\le r\le d+1}x_r+(d+1)k_x=(d+1)k_x.
\]
Summing over $x\in X$ gives
\[
 |I|=\sum_{x\in X}k_x=\frac{1}{d+1}\sum_{x\in X}\big(h_I(x)-h_0(x)\big),
\]
completing the proof.
\end{proof}

If $I_1,I_2\subseteq[M]^{d+1}$ are order ideals with $I_1\subseteq I_2$, then $h_{I_1}\le h_{I_2}$ pointwise. 
Hence, the empty ideal and the full ideal $[M]^{d+1}$ give the minimal and the maximal height functions in $\Omega_M$ respectively. 
More precisely,
\begin{equation*}
 h_0\le h\le h_M
\end{equation*}
for every $h\in\Omega_M$, where
\[
h_M(x)\coloneqq h_{[M]^{d+1}}(x)=\max\left\{h_0(x),(d+1)\left(M-\max_{1\le r\le d+1}x_r\right)\right\},\qquad x\in X .
\]
For $x\in D_M$, this gives the particularly useful identity
\[
 h_M(x)-h_0(x)=(d+1)\big(M-\operatorname{span}(x)\big).
\]
To continuously extend the height functions from $X$ to $H$, define the directed distance function
\begin{equation*}
\kappa(x)\coloneqq -(d+1)\min_{1\le r\le d+1}x_r,\qquad x\in H.
\end{equation*}
Recall that a function $f\colon G\to\mathbb R$ is said to be \emph{admissibly Lipschitz} on $G\subseteq H$ if
\begin{equation}\label{eq:23}
 f(y)-f(x)\le\kappa(y-x),\qquad \forall x,y\in G .
\end{equation}
For a height function $h$ and $x\in X$, we obtain using \eqref{def: height} that
\[
 h(x+g_r)-h(x)\le1,
\]
for each $r$. 
It therefore follows that $h$ is admissibly Lipschitz on $X$, and its smallest admissibly Lipschitz extension to $H$ is given by
\[
\overline h(x)\coloneqq\sup_{y\in X}\{h(y)-\kappa(y-x)\},\qquad x\in H .
\]
This is also the one-sided version of McShane's extension formula~\cite[Theorem 1]{McShane}.
Observe that $\overline h$ is well-defined and satisfies
\[
 h(0)-\kappa(-x)\le\overline h(x)\le h(0)+\kappa(x),
\]
for each $x\in H$. 
The rescaled height function
\[
 K_Mh(x)\coloneqq\frac{1}{M}\overline h(Mx),\qquad x\in H,
\]
is admissibly Lipschitz on $\overline D$. 

We now introduce the volume functional crucial to our application of the large deviations principle and show in Lemma~\ref{lem:volume bound} that its value on the rescaled height function $K_Mh_I$ equals the normalized size of the corresponding ideal $I$.
For any continuous function $f:\overline D\to\mathbb R$, define
\begin{equation}\label{eq:24}
 V(f)\coloneqq\frac{1}{d+1}\int_D(f-h_0)\,d\lambda.
\end{equation}

\begin{proposition}\label{lem:volume bound}
For every $M\ge1$ and every order ideal
$I\subseteq[M]^{d+1}$,
\begin{equation}\label{eq:25}
V(K_Mh_I)=\frac{|I|}{M^{d+1}}.
\end{equation}    
\end{proposition}

\begin{proof}
For $M\ge1$ and an order ideal $I\subseteq[M]^{d+1}$, set
\[
 \nu_{M,I}\coloneqq K_Mh_I-h_0.
\]
Since $h_0(Mx)=Mh_0(x)$, Lemma~\ref{lem:bijection ideal height} gives
\begin{equation}\label{eq:26}
 \frac{|I|}{M^{d+1}}
 =\frac{1}{(d+1)M^d}\sum_{x\in D_M}\nu_{M,I}\left({x\over M}\right).
\end{equation}

For each integer $k\ge1$, define
\[
B_k(u)\coloneqq
\{v\in\mathbb Z^{d+1}: ku_r-(k-1)\le v_r\le ku_r\text{ for every }1\le r\le d+1\}.
\]
The union $I_k\coloneqq\bigsqcup_{u\in I}B_k(u)$ is an order ideal in $[kM]^{d+1}$ and $|I_k|=k^{d+1}|I|$.

We now show that $I_k$ has the same rescaled height function as $I$.
By the construction of $h_I$, the largest point of $F_0\cup I$ on the diagonal through $y\in X$ is $v=y+{h_I(y)\over d+1}\mathbf1$.
Since $(d+1)\min_r(v_r-x_r)=h_I(y)-\kappa(y-x)$, taking the supremum
over all lattice diagonals gives
\[
\overline h_I(x)=(d+1)\sup_{u\in F_0\cup I}\min_{1\le r\le d+1}(u_r-x_r),
\qquad x\in H.
\]
Also,
\[
F_0=\bigsqcup_{u\in F_0} B_k(u),
\]
and the largest point of each $B_k(u)$ is $ku$. 
Therefore, the extended height function of $I_k$ satisfies
\[
\overline h_{I_k}(kx)
=(d+1)\sup_{u\in F_0\cup I}\min_{1\le r\le d+1}(ku_r-kx_r)
=k\,\overline h_I(x),
\]
hence $K_{kM}h_{I_k}=K_Mh_I$ and $\nu_{kM,I_k}=\nu_{M,I}$.
Using~\eqref{eq:26} for $I_k$, we obtain
\[
\frac{|I|}{M^{d+1}}
=\frac{|I_k|}{(kM)^{d+1}}
=\frac{1}{(d+1)(kM)^d}\sum_{x\in D_{kM}}\nu_{M,I}\!\left(\frac{x}{kM}\right).
\]
Since $\nu_{M,I}$ is continuous on $\overline D$, $X$ has covolume one, and $\lambda(\partial D)=0$, the above Riemann sum converges as $k\to\infty$ and gives
\[
 \frac{|I|}{M^{d+1}}
 =\frac{1}{d+1}\int_D\nu_{M,I}(z)\,d\lambda(z)
 =V(K_Mh_I).
\]
\end{proof}  

\section{Existence of the limiting boxed free energy}\label{sec:ldp}

We now establish that the limit~\eqref{def:b(s)} in Theorem~\ref{thm:supp} exists and express the limiting boxed free energy in terms of the entropy and volume of macroscopic height profiles.
The main input is a large deviations principle for the rescaled height functions, whose rate function is determined by the surface tension. 

We adopt the setup of Lammers~\cite{Lammers} to use Sheffield's large deviations principle.
Let $H^*$ be the space of real-valued linear functions on $H$. 
Define the $d$-dimensional simplex of \emph{admissible slopes} by
\[
\mathcal S\coloneqq\{\ell\in H^*:\ell(g_r)\le1\text{ for }1\le r\le {d+1}\},
\]
and consider the family of profiles
\[
\mathcal F\coloneqq\{f\in C(\overline D):f\text{ is admissibly Lipschitz and }
f|_{\partial D}=h_0|_{\partial D}\}.
\]
Clearly $h_0|_{\overline D}\in\mathcal F$ and so $\mathcal F\ne\emptyset$.
By Rademacher's theorem \cite[Theorem~3.1]{Heinonen}, every $f\in\mathcal F$ is differentiable almost everywhere in $D$. 
At every such point of differentiability $x\in D$, the derivative $df(x)\in H^*$ satisfies
\[
df(x)(g_r)=\lim_{t\searrow0}\frac{f(x+tg_r)-f(x)}{t}\le1,\qquad
1\le r\le d+1.
\]
Thus, for every $f\in\mathcal F$, we have $df(x)\in \mathcal S$ for almost every $x\in D$.
For any $\ell\in \mathcal S$, define
\[
[\,\ell\,](x)\coloneqq\max\{k\in\mathbb Z:k\le\ell(x),\
k\equiv h_0(x)\pmod {d+1}\},\qquad x\in X.
\]
Then $[\,\ell\,]$ is the largest height function satisfying $[\,\ell\,]\le\ell$; cf.~\cite[Lemma~2.5]{Lammers}.

To define the surface tension at $\ell\in \mathcal S$, we count height functions with boundary values prescribed by $[\,\ell\,]$.
For $n\ge1$, set
\begin{align*}
& \Pi_n\coloneqq\{a_1g_1+\cdots+a_dg_d:a_r\in\mathbb Z,\ -n\le a_r<n\},\\
& \Omega(\Pi_n,[\,\ell\,])\coloneqq\{h\in\Omega:h=[\,\ell\,]
\text{ on } X\setminus\Pi_n\}.
\end{align*}
The \emph{surface tension} $\sigma\colon\mathcal S\to\mathbb R$ is a continuous function given by
\[
\sigma(\ell)\coloneqq -\lim_{n\to\infty}\frac{1}{(2n)^d}\log|\Omega(\Pi_n,[\,\ell\,])|;
\]
see~\cite[Section 4]{KMT} and~\cite[Section 8.1]{Lammers} for the existence of the limit and the continuity of $\sigma$.
Define the \emph{surface energy functional} $\mathcal E:\mathcal F\to\mathbb R$ by
\[
 \mathcal E(f)\coloneqq\int_D\sigma\bigl(df(x)\bigr)\,d\lambda(x).
\]
The corresponding \emph{entropy} of the profile $f$ is $\varepsilon(f)\coloneqq-\mathcal E(f)$.
As observed in the proof of~\cite[Theorem 9.3]{Lammers}, 
\[
0\leq\log|\Omega(\Pi_n,h)|\leq (2n)^d\log2,\qquad \text{for all $h\in\Omega$ and $n\geq1$}.
\]
Together with the continuity of $\sigma$ and measurability of $df$, this shows that $\mathcal E$ is well-defined and satisfies
\[
-\lambda(D)\log2\leq \mathcal E(f)\leq0,\qquad f\in\mathcal F.
\]

We now apply the large deviations principle of Lammers to our boundary profile.
It is straightforward to check that the sequence $\bigl((D_M,h_0)\bigr)_{M\in\mathbb N}$ is an approximation of the boundary profile $(D,h_0|_{\partial D})$ in the sense of \cite[Definition 8.4]{Lammers}.
Let $\gamma_M$ be the uniform probability measure on $\Omega_M$, and let $\gamma_M^*$ denote its pushforward to the space $\operatorname{Lip}(\overline D)$ of admissibly Lipschitz functions under $K_M$. 
By \cite[Theorem 8.5]{Lammers}, the sequence of measures $(\gamma_M^*)_{M\in\mathbb N}$ satisfies a large deviations principle in the uniform topology with speed $M^d$ and rate function
\[
\mathcal I(f)\coloneqq\begin{cases}\mathcal E(f)-P,&\text{if }f\in\mathcal F,\\+\infty,&\text{otherwise.}\end{cases}
\]
Here $P$ is the \emph{pressure} of the boundary profile $(D,h_0|_{\partial D})$ given by
\begin{equation}\label{eq:30}
 P\coloneqq\min_{f\in\mathcal F}\mathcal E(f)=-\lim_{M\to\infty}\frac1{M^d}\log|\Omega_M|.
\end{equation}

The following is the main result of this section, obtained by combining the large deviations principle above with Varadhan's lemma.

\begin{proposition}\label{lem:boxed partition free energy}
For every $s>0$, the limit in~\eqref{def:b(s)} exists and is given by
\[
b_d(s)=\sup\{\varepsilon(f)-sV(f):f\in\mathcal F\}.
\]
Moreover, $b_d$ is nonnegative, nonincreasing, and $1$-Lipschitz. 
Here the dependence of $V$ and $\varepsilon$ on the dimension $d$ is left implicit in the notation.
\end{proposition}

\begin{proof}
Fix $s>0$. 
By the definition of $Z_{d,M}$ in~\eqref{def: Z_d} and Lemma~\ref{lem:bijection ideal height}, for $M\geq1$,
\[
Z_{d,M}(s/M)=\sum_{h\in\Omega_M} e^{-s|I_h|/M},
\]
where $I_h$ is the ideal corresponding to $h$. 
Moreover, Lemma~\ref{lem:volume bound} gives
\[
 \frac{|I_h|}{M}=M^dV(K_Mh),
 \qquad h\in\Omega_M,\ M\geq1.
\]
Since $\gamma_M$ is uniform on $\Omega_M$ and $\gamma_M^*$ is its pushforward under $K_M$, it follows that
\[
 Z_{d,M}(s/M)=|\Omega_M|
 \int_{\operatorname{Lip}(\overline D)}
 e^{-sM^dV(f)}\,d\gamma_M^*(f).
\]
Taking logarithms and dividing by $M^d$, we obtain
\begin{equation}\label{eq:31}
\begin{split}
 \frac1{M^d}\log Z_{d,M}(s/M)&=\frac1{M^d}\log|\Omega_M|
 +\frac1{M^d}\log\int_{\operatorname{Lip}(\overline D)}e^{-sM^dV(f)}\,d\gamma_M^*(f).
\end{split}
\end{equation}

To apply Varadhan's lemma~\cite[Theorem 4.3.1]{DZ}, we next show that $V$ can be replaced by a bounded continuous function without changing the integral in~\eqref{eq:31}.

The family $\mathcal F$ is uniformly bounded and equicontinuous on $\overline D$. 
Thus, by the Arzelà--Ascoli theorem, it is relatively compact in $C(\overline D)$ with respect to the uniform topology. 
Since $\mathcal F$ is also closed in $C(\overline D)$ under uniform convergence, it is in fact compact. 
Hence, the continuous function $V$ is bounded on $\mathcal F$. 
On the other hand, Lemma~\ref{lem:volume bound}, together with $0\leq |I_h|\leq M^{d+1}$, gives
\[
 0\leq V(K_Mh)\leq1,
 \qquad h\in\Omega_M,\ M\geq1.
\]
We may therefore choose $\beta>0$ such that
\[
 |V(f)|\leq\beta,\quad\text{for all } f\in\mathcal F\qquad\text{and}\qquad 
 |V(K_Mh)|\leq\beta,\quad\text{for all } h\in\Omega_M,\ M\geq1.
\]
Define
\[
\widetilde V(f)\coloneqq\max\{-\beta,\min\{V(f),\beta\}\},\qquad f\in\operatorname{Lip}(\overline D).
\]
Then $\widetilde V$ is a continuous bounded function on $\operatorname{Lip}(\overline D)$ that satisfies $\widetilde V\equiv V$ on $\mathcal F\cup\bigcup_{M\geq1}\operatorname{supp}(\gamma_M^*)$.
Varadhan's lemma therefore gives
\begin{align*}
 \lim_{M\to\infty}\frac1{M^d}\log\int_{\operatorname{Lip}(\overline D)}e^{-sM^dV(f)}\,d\gamma_M^*(f)
 &=\sup\{-s\widetilde V(f)-\mathcal I(f):f\in\operatorname{Lip}(\overline D)\}\\
 &=P-\inf\{sV(f)+\mathcal E(f):f\in\mathcal F\}.
\end{align*}
Combining this with~\eqref{eq:30} and~\eqref{eq:31}, we conclude that the required limit exists and
\[
b_d(s)=-\inf\{\mathcal E(f)+sV(f):f\in\mathcal F\}=\sup\{\varepsilon(f)-sV(f):f\in\mathcal F\}.
\]

To establish the remaining properties of $b_d$, let $0<s\leq t$. 
The bound $0\leq|I|\leq M^{d+1}$ gives
\[
 e^{-(t-s)M^d}Z_{d,M}(s/M)\leq Z_{d,M}(t/M)\leq Z_{d,M}(s/M).
\]
Taking logarithms and dividing by $M^d$ gives
\begin{equation}\label{eq:32}
 -(t-s)\leq\frac1{M^d}\log Z_{d,M}(t/M)-\frac1{M^d}\log Z_{d,M}(s/M)\leq0,
\end{equation}
for all $M\geq1$. 
Letting $M\to\infty$ shows that $b_d$ is nonincreasing and $1$-Lipschitz.
Since the empty ideal contributes $1$ to $Z_{d,M}(s/M)$, we also have
\[
 Z_{d,M}(s/M)\geq1, \qquad \text{for all } M\geq1,
\]
and hence $b_d(s)\geq0$.
\end{proof}

\section{Proof of Theorem~\ref{thm:supp}}\label{sec: truncation argument}

We begin by comparing the partition generating function  with the boxed partition generating function.

\begin{proposition}\label{lem:ineq Z_d Z_d,M}
For every $M\ge1$, $t>0$, and $0<\varepsilon<1/2$, the following inequalities hold:
\begin{align*}
& Z_d(t)\le Z_{d,M}\bigl((1-2\varepsilon)t\bigr)
\prod\biggl(1-e^{-\frac{|\boldsymbol{i}|_1}{d}\varepsilon t}\biggr)^{-2},\\
& \log\prod\biggl(1-e^{-|\boldsymbol{i}|_1t}\biggr)^{-1}\le d\,\zeta(d+1)\,t^{-d}e^{-Mt},
\end{align*}
where the products run over all $\boldsymbol{i}\in\mathbb N^d$ such that $\max_{1\le r\le d} i_r>M$.
\end{proposition}

\begin{figure}[H]
\scalebox{0.80}{%
\begin{tikzpicture}[
  x=0.54cm,y=0.54cm,font=\small,
  cell/.style={draw=white,line width=0.35pt},
  kept/.style={cell,fill=blue!17},
  removedone/.style={cell,fill=black!9},
  removedtwo/.style={cell,fill=orange!15},
  outline/.style={draw=blue!55!black,line width=0.8pt},
  guide/.style={draw=purple,densely dashed,line width=0.65pt},
  flow/.style={-{Stealth[length=2.1mm]},line width=0.75pt},
  every node/.style={inner sep=1.5pt}
]
\begin{scope}[shift={(-7.5,0)}]
\path[kept] (0,0) rectangle ++(1,1);
\path[kept] (0,1) rectangle ++(1,1);
\path[kept] (0,2) rectangle ++(1,1);
\path[kept] (0,3) rectangle ++(1,1);
\path[kept] (0,4) rectangle ++(1,1);
\path[kept] (0,5) rectangle ++(1,1);
\path[kept] (0,6) rectangle ++(1,1);
\path[kept] (1,0) rectangle ++(1,1);
\path[kept] (1,1) rectangle ++(1,1);
\path[kept] (1,2) rectangle ++(1,1);
\path[kept] (1,3) rectangle ++(1,1);
\path[kept] (1,4) rectangle ++(1,1);
\path[kept] (1,5) rectangle ++(1,1);
\path[kept] (2,0) rectangle ++(1,1);
\path[kept] (2,1) rectangle ++(1,1);
\path[kept] (2,2) rectangle ++(1,1);
\path[kept] (2,3) rectangle ++(1,1);
\path[kept] (2,4) rectangle ++(1,1);
\path[kept] (3,0) rectangle ++(1,1);
\path[kept] (3,1) rectangle ++(1,1);
\path[kept] (3,2) rectangle ++(1,1);
\path[kept] (4,0) rectangle ++(1,1);
\path[kept] (4,1) rectangle ++(1,1);
\draw[outline] (0,0) -- (0,7) -- (1,7) -- (1,6) -- (2,6) -- (2,5) -- (3,5) -- (3,3) -- (4,3) -- (4,2) -- (5,2) -- (5,0) -- (0,0);
\draw[flow,black!50,line width=0.45pt] (0,0) -- (5.7,0) node[right] {$x$};
\draw[flow,black!50,line width=0.45pt] (0,0) -- (0,7.65) node[above] {$y$};
\draw[guide] (0,0) rectangle (3,3);
\node[below] at (3,-0.12) {\textcolor{purple}{$M$}};
\node[left] at (-0.12,3) {\textcolor{purple}{$M$}};
\node at (2.5,-2.0) {The ideal $I$ for the partition $(7,6,5,3,2)$ };
\node at (4.8,-0.5) {{base}};
\node[rotate=90] at (-0.6,6.0) {{height}};
\end{scope}
\begin{scope}[shift={(6.0,0)}]
\path[removedone] (0,0) rectangle ++(1,1);
\path[removedone] (0,1) rectangle ++(1,1);
\path[removedone] (0,2) rectangle ++(1,1);
\path[removedone] (0,3) rectangle ++(1,1);
\path[removedone] (0,4) rectangle ++(1,1);
\path[removedone] (0,5) rectangle ++(1,1);
\path[removedone] (0,6) rectangle ++(1,1);
\path[removedone] (1,0) rectangle ++(1,1);
\path[removedone] (1,1) rectangle ++(1,1);
\path[removedone] (1,2) rectangle ++(1,1);
\path[removedone] (1,3) rectangle ++(1,1);
\path[removedone] (1,4) rectangle ++(1,1);
\path[removedone] (1,5) rectangle ++(1,1);
\path[removedone] (2,0) rectangle ++(1,1);
\path[removedone] (2,1) rectangle ++(1,1);
\path[removedone] (2,2) rectangle ++(1,1);
\path[removedone] (2,3) rectangle ++(1,1);
\path[removedone] (2,4) rectangle ++(1,1);
\path[removedone] (3,0) rectangle ++(1,1);
\path[removedone] (3,1) rectangle ++(1,1);
\path[removedone] (3,2) rectangle ++(1,1);
\path[removedone] (4,0) rectangle ++(1,1);
\path[removedone] (4,1) rectangle ++(1,1);
\draw[black!22,line width=0.45pt] (0,0) -- (0,7) -- (1,7) -- (1,6) -- (2,6) -- (2,5) -- (3,5) -- (3,3) -- (4,3) -- (4,2) -- (5,2) -- (5,0) -- (0,0);
\path[kept] (0,0) rectangle ++(1,1);
\path[kept] (0,1) rectangle ++(1,1);
\path[kept] (0,2) rectangle ++(1,1);
\path[kept] (0,3) rectangle ++(1,1);
\path[kept] (1,0) rectangle ++(1,1);
\path[kept] (1,1) rectangle ++(1,1);
\path[kept] (1,2) rectangle ++(1,1);
\path[kept] (2,0) rectangle ++(1,1);
\path[kept] (2,1) rectangle ++(1,1);
\draw[outline] (0,0) -- (0,4) -- (1,4) -- (1,3) -- (2,3) -- (2,2) -- (3,2) -- (3,0) -- (0,0);
\draw[flow,black!50,line width=0.45pt] (0,0) -- (5.7,0) node[right] {$x$};
\draw[flow,black!50,line width=0.45pt] (0,0) -- (0,7.65) node[above] {$y$};
\draw[guide] (0,0) rectangle (3,3);
\node[below] at (3,-0.12) {\textcolor{purple}{$M$}};
\node[left] at (-0.12,3) {\textcolor{purple}{$M$}};
\node at (2.5,-2.0) {The ideal $I^{\mathrm{in}}$ for the partition $(4,3,2)$};
\node at (4.8,-0.5) {{base}};
\node[rotate=90] at (-0.6,6.0) {{height}};
\end{scope}
\begin{scope}[shift={(19,0)}]
\path[removedone] (0,0) rectangle ++(1,1);
\path[removedone] (0,1) rectangle ++(1,1);
\path[removedone] (0,2) rectangle ++(1,1);
\path[removedone] (0,3) rectangle ++(1,1);
\path[removedone] (0,4) rectangle ++(1,1);
\path[removedone] (0,5) rectangle ++(1,1);
\path[removedone] (0,6) rectangle ++(1,1);
\path[removedone] (1,0) rectangle ++(1,1);
\path[removedone] (1,1) rectangle ++(1,1);
\path[removedone] (1,2) rectangle ++(1,1);
\path[removedone] (1,3) rectangle ++(1,1);
\path[removedone] (1,4) rectangle ++(1,1);
\path[removedone] (1,5) rectangle ++(1,1);
\path[removedone] (2,0) rectangle ++(1,1);
\path[removedone] (2,1) rectangle ++(1,1);
\path[removedone] (2,2) rectangle ++(1,1);
\path[removedone] (2,3) rectangle ++(1,1);
\path[removedone] (2,4) rectangle ++(1,1);
\path[removedone] (3,0) rectangle ++(1,1);
\path[removedone] (3,1) rectangle ++(1,1);
\path[removedone] (3,2) rectangle ++(1,1);
\path[removedone] (4,0) rectangle ++(1,1);
\path[removedone] (4,1) rectangle ++(1,1);
\draw[black!22,line width=0.45pt] (0,0) -- (0,7) -- (1,7) -- (1,6) -- (2,6) -- (2,5) -- (3,5) -- (3,3) -- (4,3) -- (4,2) -- (5,2) -- (5,0) -- (0,0);
\path[removedtwo] (0,0) rectangle ++(1,1);
\path[removedtwo] (0,1) rectangle ++(1,1);
\path[removedtwo] (0,2) rectangle ++(1,1);
\path[removedtwo] (0,3) rectangle ++(1,1);
\path[removedtwo] (1,0) rectangle ++(1,1);
\path[removedtwo] (1,1) rectangle ++(1,1);
\path[removedtwo] (1,2) rectangle ++(1,1);
\path[removedtwo] (2,0) rectangle ++(1,1);
\path[removedtwo] (2,1) rectangle ++(1,1);
\draw[violet!50!black,line width=0.5pt] (0,0) -- (0,4) -- (1,4) -- (1,3) -- (2,3) -- (2,2) -- (3,2) -- (3,0) -- (0,0);
\path[kept] (0,0) rectangle ++(1,1);
\path[kept] (0,1) rectangle ++(1,1);
\path[kept] (0,2) rectangle ++(1,1);
\path[kept] (1,0) rectangle ++(1,1);
\path[kept] (1,1) rectangle ++(1,1);
\draw[outline] (0,0) -- (0,3) -- (1,3) -- (1,2) -- (2,2) -- (2,0) -- (0,0);
\draw[flow,black!50,line width=0.45pt] (0,0) -- (5.7,0) node[right] {$x$};
\draw[flow,black!50,line width=0.45pt] (0,0) -- (0,7.65) node[above] {$y$};
\draw[guide] (0,0) rectangle (3,3);
\node[below] at (3,-0.12) {\textcolor{purple}{$M$}};
\node[left] at (-0.12,3) {\textcolor{purple}{$M$}};
\node at (2.5,-2.0) {The ideal $J$ for the partition $(2,2,1)$ };
\node at (4.8,-0.5) {{height}};
\node[rotate=90] at (-0.6,6.0) {{base}};
\end{scope}
\draw[-{Stealth[length=3mm,width=2mm]},thick]
  (-1.6,4.7) -- (4.0,4.7);
\node[align=center] at (1.23,3.4)
  {$a^{\mathrm{out}}_4=1$\\[2pt]$a^{\mathrm{out}}_5=2$};
\draw[-{Stealth[length=3mm,width=2mm]},thick]
  (12,4.7) -- (17.6,4.7);
\node at (14.73,3.65) {$c^{\mathrm{out}}_4=1$};
\end{tikzpicture}}
\caption{Constructing $I^{\mathrm{in}}$ and $J$ for an ordinary partition with $M=3$.}\label{fig:twocuts}
\end{figure}
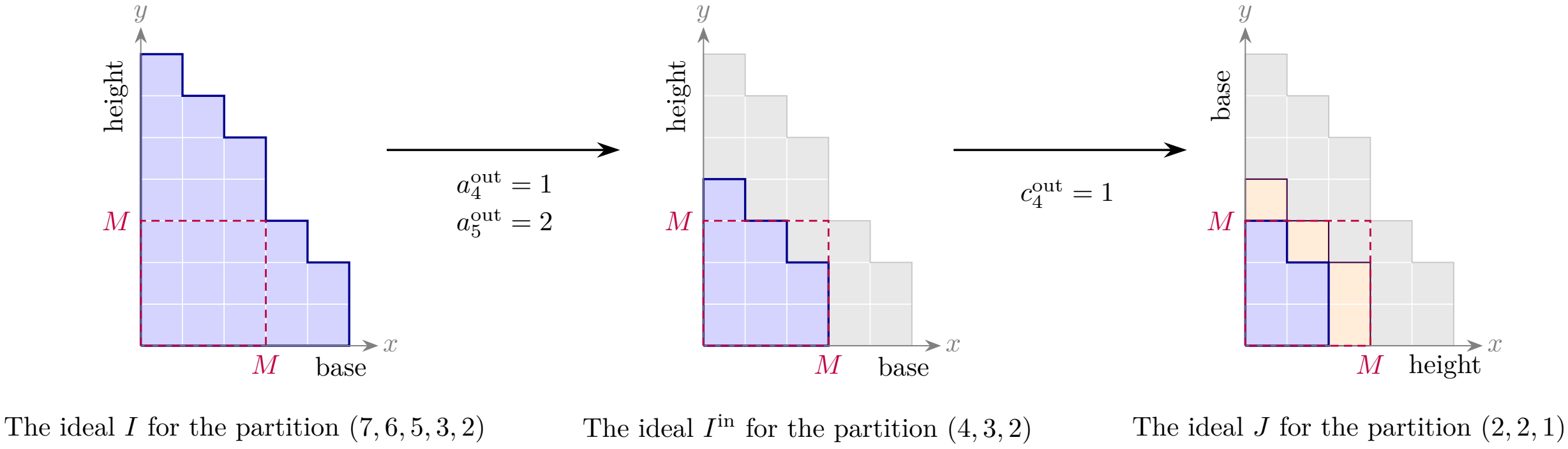

\begin{proof}
Fix $M\ge1$, $t>0$, and $0<\varepsilon<1/2$. 
Let $\pi$ be the $d$-dimensional partition corresponding to the finite order ideal $I$ in $\mathbb N^{d+1}$, and let $a$ be its deficit array. 
Define
\[
a^{\mathrm{in}}_{\boldsymbol{i}}\coloneqq
\begin{cases}
a_{\boldsymbol{i}},&\boldsymbol{i}\in[M]^d,\\
0,&\text{otherwise},
\end{cases}
\qquad a^{\mathrm{out}}\coloneqq a-a^{\mathrm{in}}.
\]
Let $\pi^{\mathrm{in}}$ be the $d$-dimensional partition corresponding to the finitely supported array $a^{\mathrm{in}}$ under the bijection in Lemma~\ref{lem:corner counts reconstruction}, and let $I^{\mathrm{in}}$ be its corresponding ideal. 
Since $a^{\mathrm{in}}\le a$, monotonicity gives $\pi^{\mathrm{in}}\le\pi$ and hence $I^{\mathrm{in}}\subseteq I$. 
For $\boldsymbol{i}\notin[M]^d$, we obtain from~\eqref{def:deficit} that
\[
\pi^{\mathrm{in}}_{\boldsymbol{i}}=\max_{1\le r\le d}\pi^{\mathrm{in}}_{\boldsymbol{i}+e_r}.
\]
Since $\pi^{\mathrm{in}}$ has finite support, backward induction on $i_1+\cdots+i_d$ gives $\pi^{\mathrm{in}}_{\boldsymbol{i}}=0$ whenever $\max_{1\le r\le d} i_r>M$. 
This implies $I^{\mathrm{in}}\subseteq[M]^d\times\mathbb N$.

We repeat this construction for $I^{\mathrm{in}}$, taking the first coordinate as the height and the remaining $d$ coordinates as the base; cf. Figure~\ref{fig:twocuts} for an ordinary partition example.
Let $c$ be the deficit array of $I^{\mathrm{in}}$ in this orientation, and denote the resulting ideal and the discarded deficit array by $J$ and $c^{\mathrm{out}}$ respectively.
Then $J\subseteq I^{\mathrm{in}}\cap\bigl(\mathbb N\times[M]^d\bigr)\subseteq[M]^{d+1}$. 
Moreover, reversing the two operations shows that the map
\begin{equation}\label{eq:33}
I\longmapsto(J,a^{\mathrm{out}},c^{\mathrm{out}})
\end{equation}
is injective.

Since $J\subseteq I^{\mathrm{in}}\subseteq I$, $a^{\mathrm{out}}\le a$, and $c^{\mathrm{out}}\le c$, it follows from Lemma~\ref{lem: Yel bound} that
\[
(1-2\varepsilon)|J|+\frac{\varepsilon}{d}
\Bigl(T\bigl(a^{\mathrm{out}}\bigr)+T\bigl(c^{\mathrm{out}}\bigr)\Bigr)\le |I|.
\]
Hence, for any finite order ideal $I$,
\[
e^{-|I|t}\le e^{-|J|(1-2\varepsilon)t}
e^{-\frac{T(a^{\mathrm{out}})}{d}\varepsilon t}
e^{-\frac{T(c^{\mathrm{out}})}{d}\varepsilon t}.
\]
Summing over all such ideals and using the injectivity of the map in \eqref{eq:33}, we obtain
\[
 Z_d(t)\le Z_{d,M}\bigl((1-2\varepsilon)t\bigr)
 \left(\sum_a e^{-\frac{T(a)}{d}\varepsilon t}\right)^2,
\]
where the sum runs over all finitely supported arrays $a$ such that $a_{\boldsymbol{i}}=0$ whenever $\boldsymbol{i}\in[M]^d$.
Using the definition of $T$ in \eqref{def:T}, it therefore follows that
\[
Z_d(t)\le Z_{d,M}\bigl((1-2\varepsilon)t\bigr)
\left(\prod_{\substack{\boldsymbol{i}\in\mathbb N^d\\\max_r i_r>M}}
 \sum_{m=0}^\infty e^{-\frac{|\boldsymbol{i}|_1}{d}m\varepsilon t}\right)^2,
\]
which gives the first inequality.

To prove the second inequality, we first use the Taylor expansion of $\log(1-x)$ in \eqref{eq:log expansion} and obtain
\[
\log\prod_{\substack{\boldsymbol{i}\in\mathbb N^d\\\max_r i_r>M}}
\Bigl(1-e^{-|\boldsymbol{i}|_1 t}\Bigr)^{-1}
=\sum_{\substack{\boldsymbol{i}\in\mathbb N^d\\\max_r i_r>M}}
 \sum_{m=1}^\infty\frac{e^{-|\boldsymbol{i}|_1 tm}}m.
\]
By Tonelli's Theorem, it follows that this is at most
\begin{align*}
d\sum_{m=1}^\infty\frac1m\sum_{j=M+1}^\infty e^{-tmj}
  \left(\sum_{k=1}^\infty e^{-tmk}\right)^{d-1}
=d\sum_{m=1}^\infty\frac1m\frac{e^{-Mtm}}{(e^{tm}-1)^d}.
\end{align*}
Using $tm\le e^{tm}-1$ and $e^{-Mtm}\le e^{-Mt}$, we obtain the second inequality.
\end{proof}

Taking logarithms in the first inequality and using the second with $t$ replaced by $\varepsilon t/d$ gives the following corollary.

\begin{corollary}\label{cor:log Z ineq}
For every $M\ge1$, $t>0$, and $0<\varepsilon<1/2$,
\[
t^d\log Z_d(t)\le t^d\log Z_{d,M}\bigl((1-2\varepsilon)t\bigr)
  +2d^{d+1}\zeta(d+1)\varepsilon^{-d} e^{-\varepsilon Mt/d}.
\]
\end{corollary}

Before proceeding to the proof of Theorem~\ref{thm:supp}, we establish the following auxiliary lemma.

\begin{lemma}\label{stmt:10}
For every $R,s>0$,
\begin{equation}\label{eq:34}
\lim_{t\searrow0}t^d\log Z_{d,{\lfloor R/t\rfloor}}(st)=R^d b_d(Rs).
\end{equation}
\end{lemma}

\begin{proof}
Fix $R,s>0$ and put $M=\lfloor R/t\rfloor$ for $0<t\le R$. 
Since $R-t<Mt\le R$, we have $Mt\to R$ and $M\to\infty$ as $t\searrow0$.
Using the triangle inequality together with \eqref{eq:32} and the definition of $b_d$ in \eqref{def:b(s)}, we obtain
\[
\Bigl|M^{-d}\log Z_{d,M}(st)-b_d(Rs)\Bigr|\le s\bigl|Mt-R\bigr|
+\Bigl|M^{-d}\log Z_{d,M}(Rs/M)-b_d(Rs)\Bigr|\longrightarrow0,\qquad\text{as }t\searrow0.
\]
Hence,
\[
\lim_{t\searrow0}t^d\log Z_{d,M}(st)=\lim_{t\searrow0}(Mt)^d
 \times\lim_{t\searrow0}M^{-d}\log Z_{d,M}(st)=R^d b_d(Rs),
\]
which completes the proof.
\end{proof}

\begin{proof}[Proof of Theorem~\ref{thm:supp}]
Let
\[
A_{\inf}\coloneqq\liminf_{t\searrow0}t^d\log Z_d(t),\qquad
A_{\sup}\coloneqq\limsup_{t\searrow0}t^d\log Z_d(t).
\]
By Proposition~\ref{prp:bounds Z log},
\begin{equation}\label{eq:35}
\frac{d^d}{(d+1)!}\left(\log2+\frac{\log(3/2)}{3^d}\right)^{d+1}
\le A_{\inf}\le A_{\sup}\le d^d\zeta(d+1).
\end{equation}
For every $R>0$, we have $Z_{d,{\lfloor R/t\rfloor}}(t)\le Z_d(t)$ for all sufficiently small $t>0$. 
Thus, putting $s=1$ in Lemma~\ref{stmt:10} gives
\begin{equation}\label{eq:36}
\sup_{R>0}R^d b_d(R)\le A_{\inf}.
\end{equation}
Fix $R>0$ and $0<\varepsilon<1/2$. 
By Corollary~\ref{cor:log Z ineq},
\[
t^d\log Z_d(t)\le t^d\log Z_{d,{\lfloor R/t\rfloor}}\bigl((1-2\varepsilon)t\bigr)
+2d^{d+1}\zeta(d+1)\varepsilon^{-d}e^{-\varepsilon\lfloor R/t\rfloor t/d},
\qquad 0<t\le R.
\]
Putting $s=1-2\varepsilon$ in Lemma~\ref{stmt:10}, we thus obtain
\begin{align*}
A_{\sup}
&\le R^d b_d\bigl(R(1-2\varepsilon)\bigr)
 +2d^{d+1}\zeta(d+1)\varepsilon^{-d}e^{-\varepsilon R/d}\\
&\le (1-2\varepsilon)^{-d}\sup_{S>0}S^d b_d(S)
 +2d^{d+1}\zeta(d+1)\varepsilon^{-d}e^{-\varepsilon R/d}.
\end{align*}
Letting $R\to\infty$ and then $\varepsilon\searrow0$, we have
\begin{equation}\label{eq:37}
 A_{\sup}\le\sup_{R>0}R^d b_d(R).
\end{equation}
Combining \eqref{eq:35}, \eqref{eq:36}, and \eqref{eq:37}, it follows that the limit in \eqref{def:a_d} exists and
\[
\frac{d^d}{(d+1)!}\left(\log2+\frac{\log(3/2)}{3^d}\right)^{d+1}\le A_d=\sup_{R>0}R^d b_d(R)\le d^d\zeta(d+1).
\]
Moreover, $Z_{d,{\lfloor R/t\rfloor}}(t)$ is nondecreasing in $R$ for a fixed $0<t\le R$. 
Therefore, taking limits as $t\searrow0$ in Lemma~\ref{stmt:10} with $s=1$ shows that $R^d b_d(R)$ is nondecreasing in $R$. 
Hence,
\[
\lim_{R\to\infty}R^d b_d(R)=\sup_{R>0}R^d b_d(R).
\]

Together with the existence of the limiting boxed free energy established in Section~\ref{sec:ldp}, this completes the proof of Theorem~\ref{thm:supp}.
\end{proof}

\section{Proof of the main theorem}

We first establish a probabilistic estimate for the size of a random partition, which we then use to prove Theorem~\ref{stmt:1} and Corollary~\ref{cor:constant}.

\begin{lemma}\label{stmt:12}
For each $t>0$, let $\mathcal N$ denote the size of a random $d$-dimensional partition, with distribution given by
\[
\mathbb P_t(\mathcal N=n)\coloneqq\frac{p_d(n)e^{-nt}}{Z_d(t)},\qquad n=0,1,2,\ldots.
\]
For every $0<\delta<dA_d$, there exists a constant $C_\delta>0$ such that for all sufficiently small $t>0$,
\[
\mathbb P_t\Bigl(\bigl|t^{d+1}\mathcal N-dA_d\bigr|\ge\delta\Bigr)\le 2e^{-C_\delta t^{-d}}.
\]
In particular, $t^{d+1}\mathcal N$ converges to $dA_d$ in $\mathbb P_t$-probability as $t\searrow0$.
\end{lemma}

\begin{proof}
Fix $0<\delta<dA_d$ and let $\mathbb E_t$ denote the expectation under the probability distribution $\mathbb P_t$. 
By the definition of $\mathbb P_t$,
\[
 \mathbb E_t\bigl[e^{st\mathcal N}\bigr]=\frac{Z_d\bigl((1-s)t\bigr)}{Z_d(t)},\qquad
 \mathbb E_t\bigl[e^{-st\mathcal N}\bigr]=\frac{Z_d\bigl((1+s)t\bigr)}{Z_d(t)},\qquad\text{for }0<s<1.
\]
Hence by Markov's inequality \cite[p.~80]{Billingsley}, we obtain
\begin{align*}
\mathbb P_t\Bigl(t^{d+1}\mathcal N\ge dA_d+\delta\Bigr)
 &=\mathbb P_t\!\left(e^{st\mathcal N}\ge e^{(dA_d+\delta)st^{-d}}\right)
 \le e^{-(dA_d+\delta)st^{-d}}\frac{Z_d\bigl((1-s)t\bigr)}{Z_d(t)},\\
\mathbb P_t\Bigl(t^{d+1}\mathcal N\le dA_d-\delta\Bigr)
 &=\mathbb P_t\!\left(e^{-st\mathcal N}\ge e^{-(dA_d-\delta)st^{-d}}\right)
 \le e^{(dA_d-\delta)st^{-d}}\frac{Z_d\bigl((1+s)t\bigr)}{Z_d(t)}.
\end{align*}
Observe that, upon taking logarithms and multiplying by $t^d$, the above two bounds satisfy
\begin{align*}
 &\lim_{t\searrow0} t^d\log\!\left\{e^{-(dA_d+\delta)st^{-d}}\frac{Z_d\bigl((1-s)t\bigr)}{Z_d(t)}\right\}
    =-(dA_d+\delta)s+A_d(1-s)^{-d}-A_d,\\
&\lim_{t\searrow0} t^d\log\!\left\{e^{(dA_d-\delta)st^{-d}}\frac{Z_d\bigl((1+s)t\bigr)}{Z_d(t)}\right\}
    =(dA_d-\delta)s+A_d(1+s)^{-d}-A_d,
\end{align*}
respectively, for $0<s<1$.
As $s\searrow0$, both of these limits converge to $0$, and their right derivatives at $s=0$ are both $-\delta<0$. 
Hence, we may fix a sufficiently small $s\in(0,1)$ so that both limits are negative. 
Now choose $C_\delta>0$ such that these limits are less than $-C_\delta$. Then, for all sufficiently small $t>0$, we have
\[
t^d\log\!\left\{e^{-(dA_d+\delta)st^{-d}}\frac{Z_d\bigl((1-s)t\bigr)}{Z_d(t)}\right\}<-C_\delta,\quad
t^d\log\!\left\{e^{(dA_d-\delta)st^{-d}}\frac{Z_d\bigl((1+s)t\bigr)}{Z_d(t)}\right\}<-C_\delta.
\]
Hence, for all such $t>0$,
\[
\mathbb P_t\Bigl(\bigl|t^{d+1}\mathcal N-dA_d\bigr|\ge\delta\Bigr)
 \le\mathbb P_t\Bigl(t^{d+1}\mathcal N\ge dA_d+\delta\Bigr)+\mathbb P_t\Bigl(t^{d+1}\mathcal N
 \le dA_d-\delta\Bigr)
 \le 2e^{-C_\delta t^{-d}}.
\]
\end{proof}

With all these results in hand, we now prove our main theorem.

\begin{proof}[Proof of Theorem~\ref{stmt:1}]
By the definition of $Z_d$ in \eqref{def: Z_d}, we have for $t>0$ and $n\ge0$,
\[
 p_d(n)e^{-nt}\le Z_d(t).
\]
Taking logarithms gives
\[
 \log p_d(n)\le nt+\log Z_d(t).
\]
For $n\ge1$, take $t=(dA_d/n)^{1/(d+1)}$. Dividing by $n^{d/(d+1)}$ and using \eqref{def:a_d}, we obtain
\begin{equation}\label{eq:38}
 \limsup_{n\to\infty}\frac{\log p_d(n)}{n^{d/(d+1)}}
 \le(d+1)\left(\frac {A_d}{d^d}\right)^{1/(d+1)}.
\end{equation}

Note that $p_d(n)$ is nondecreasing. 
Indeed, increasing the entry $\pi_{\boldsymbol{1}}$ by one gives an injection from the set of $d$-dimensional partitions of size $n$ into the set of $d$-dimensional partitions of size $n+1$. 
Fix $0<\delta<dA_d$ and put $t_n=\bigl((dA_d+\delta)/n\bigr)^{1/(d+1)}$ for $n\ge1$. 
By Lemma~\ref{stmt:12},
\[
\mathbb P_{t_n}\Bigl(\bigl(dA_d-\delta\bigr)t_n^{-(d+1)}<\mathcal N<n\Bigr)
 =1-\mathbb P_{t_n}\Bigl(\bigl|t_n^{d+1}\mathcal N-dA_d\bigr|\ge\delta\Bigr)\ge\frac12,
\]
for all sufficiently large $n$.
By the definition of $\mathbb P_{t_n}$ and the monotonicity of $p_d$, it follows that
\[
 \frac12 Z_d(t_n)\le\sum_{(dA_d-\delta)t_n^{-(d+1)}<m<n}p_d(m)e^{-mt_n}
 \le np_d(n)e^{-(dA_d-\delta)t_n^{-d}},
\]
for all such $n$. 
Taking logarithms and dividing by $n^{d/(d+1)}$, we obtain
\[
\liminf_{n\to\infty}\frac{\log p_d(n)}{n^{d/(d+1)}}
 \ge\frac{(d+1)A_d-\delta}{(dA_d+\delta)^{d/(d+1)}}.
\]
Letting $\delta\searrow0$, we have
\[
 \liminf_{n\to\infty}\frac{\log p_d(n)}{n^{d/(d+1)}}
 \ge(d+1)\left(\frac {A_d}{d^d}\right)^{1/(d+1)}.
\]
Together with \eqref{eq:38}, this completes the proof of Theorem~\ref{stmt:1} and Corollary~\ref{cor:constant}.
\end{proof}

\bibliographystyle{amsplain}
\bibliography{ref}
\end{document}